\documentclass[a4paper,11pt]{article}

\usepackage{amsmath}
\usepackage{amssymb}
\usepackage{amsthm}
\usepackage{amsfonts}
\usepackage{mathtools}
\usepackage{xcolor}
\usepackage{url}
\usepackage{iftex}
\usepackage{graphicx}

\numberwithin{equation}{section}

\theoremstyle{plain}
\newtheorem{theorem}{Theorem}[section]
\newtheorem{proposition}{Proposition}[section]
\newtheorem{lemma}{Lemma}[section]
\newtheorem{corollary}{Corollary}[section]
\newtheorem{conjecture}{Conjecture}[section]

\theoremstyle{definition}
\newtheorem{definition}{Definition}[section]

\theoremstyle{remark}
\newtheorem{remark}{Remark}[section]

\begin{document}
\title{\textbf{The Hitting Time Asymmetry Index of Graphs}
\vspace{10mm}}

\author{
Shunya Tamura \\
Okegawa City Okegawa West Junior High School \\
3680-1 Kawataya, Okegawa, Saitama 363-0027, Japan \\
Corresponding author: 
shunya.tamura059@gmail.com \\
\\ \\
Jos\'e Luis Palacios \\
Department of Electrical and Computer Engineering, University of New Mexico \\
Albuquerque, NM 87131, USA \\
jpalacios@unm.edu \\
\\ \\
Aleksandar Petojevi\'c \\
Faculty of Education, University of Novi Sad \\
Podgori\v{c}ka 4, 25000 Sombor, Republic of Serbia \\
apetoje@uns.ac.rs
}

\date{}

\thispagestyle{empty}
\maketitle
\begin{abstract}
We study the hitting-time asymmetry index $\mathcal{A}$, introduced in our
earlier decomposition of the hitting time index. Classical tree
hitting-time identities of Georgakopoulos and Wagner imply
$\mathcal{A}(T)=TTI(T)$, where $TTI$ denotes total transmission
irregularity. Using this connection, we establish a comparison with the
Mostar index, with equality precisely for stars, and obtain bounds in
terms of the Wiener and hyper-Wiener indices.
We revisit the conjecture from our earlier paper
\cite{TamuraPalaciosPetojevic2026} that the path uniquely maximizes
$\mathcal{A}$ among trees of fixed order.
Our main approach is a stronger comparison of the partial sums $D_k$
of the largest and smallest transmissions.
We prove this comparison for $k=1,2$ in every admissible order and show
that equality for $k=2$ characterizes the path.
Together with a positive-coefficient representation of $\mathcal{A}$,
this proves that the full partial-sum conjecture implies the earlier
path conjecture, including uniqueness.
We also establish the path inequality asymptotically for families of sublinear diameter
and for starlike trees with arms of length at most $3$ when $n\geq13$.
Both conjectures are verified for all non-isomorphic trees of orders
$2$ through $15$, with code and exact enumeration results supplied.
\end{abstract}


\section{Introduction}
\label{sec:introduction}

For a simple random walk on a finite connected graph, the expected hitting time
$H_{uv}$ from a vertex $u$ to a vertex $v$ does not in general satisfy
$H_{uv}=H_{vu}$.
On the other hand, the symmetric part of the hitting times is closely related
to the effective resistance, and the commute time identity
\[
H_{uv}+H_{vu}
=
2mR_G(u,v)
\]
is well known
\cite{ChandraEtAl1989,Tetali1991}.
This identity is a fundamental result connecting random walks and electrical
network theory, and it has been widely used in the study of effective resistance
and the Kirchhoff index
\cite{DoyleSnell1984,KleinRandic1993,GutmanMohar1996}.

Palacios introduced the hitting time index as a probabilistic molecular
graph invariant by using the larger of the two hitting times for each pair
of vertices \cite{Palacios2025}.
Since then, bounds, extremal problems, and graph operations related to this
index have been studied
\cite{PalaciosSantamaria2025,HeEtAl2026,LiangEtAl2026,
OrlicEtAl2026,PalaciosPetojevic2026}.
In our previous work \cite{TamuraPalaciosPetojevic2026},
we decomposed the hitting time index into a symmetric term involving the
Kirchhoff index and a term measuring the asymmetry of hitting times.
The asymmetry term is given by
\[
\mathcal{A}(G)
=
\frac{1}{2}
\sum_{\{u,v\}\subseteq V(G)}
|H_{uv}-H_{vu}|.
\]
In this paper, we consider $\mathcal{A}(G)$ as an independent graph invariant,
call it the hitting-time asymmetry index, and study its structural properties.

For the hitting time index, we have
\[
HT(G)=mKf(G)+\mathcal{A}(G).
\]
Here, the first term is the symmetric part arising from the commute time identity,
while $\mathcal{A}(G)$ represents the asymmetric part arising from the difference
between the two directed hitting times.
Thus, $\mathcal{A}(G)$ can be regarded as a quantity that captures directional
information of hitting times which is not contained in the Kirchhoff index.
Georgakopoulos and Wagner~\cite{GeorgakopoulosWagner2017} related
hitting times on trees to vertex distance sums.
Their formula for $H_{uv}$ immediately identifies the hitting-time
asymmetry index of a tree with its total transmission irregularity.
We use this identification as the starting point for the comparisons
and extremal questions studied here.
The transmission of a vertex $u$ is defined by
\[
\operatorname{Tr}_G(u)
=
\sum_{x\in V(G)}d_G(u,x).
\]
Azari~\cite{Azari2025} introduced the total transmission irregularity number
(hereafter, the TTI number), based on the differences of transmissions between
pairs of vertices, by
\[
TTI(G)
=
\sum_{\{u,v\}\subseteq V(G)}
\left|
\operatorname{Tr}_G(u)-\operatorname{Tr}_G(v)
\right|.
\]
The classical tree hitting-time formula gives, for every tree $T$,
\[
\mathcal{A}(T)=TTI(T).
\]
Thus, the asymmetry of hitting times on trees is completely described by the
irregularity of transmissions.

We further clarify the relation with the Mostar index and show that, for every
tree $T$,
\[
\mathcal{A}(T)\geq Mo(T),
\]
with equality if and only if $T\cong S_n$.
This result gives a direct relation between hitting-time asymmetry and
distance-unbalancedness for trees.

Using a transmission formulation of the tree hitting-time bounds in
\cite{GeorgakopoulosWagner2017}, we obtain upper bounds for
$\mathcal{A}(T)$ in terms of the Wiener and hyper-Wiener indices.
We also specialize the ordered-gap and range formulas from
\cite{TamuraPalaciosPetojevic2026} to transmissions.
The partial-sum representation developed below provides the basis for
our stronger extremal comparison.

We also consider extremal problems for trees of fixed order.
It follows from a known lower bound that the star $S_n$ uniquely minimizes
$\mathcal{A}(T)$.
For the maximum, we revisit the conjecture stated in the conclusion
of our earlier paper~\cite{TamuraPalaciosPetojevic2026}:
\[
\mathcal{A}(T)\leq\mathcal{A}(P_n),
\]
with equality if and only if $T\cong P_n$.

One motivation for this conjecture comes from the corresponding extremal problem
for the hitting time index.
For a tree $T$,
\[
HT(T)=(n-1)Kf(T)+\mathcal{A}(T)
\]
holds.
Since $Kf(T)=W(T)$ for every tree $T$, and the path $P_n$ uniquely maximizes
the Wiener index among all trees of order $n$
\cite{EntringerJacksonSnyder1976}, we have
\[
Kf(T)\leq Kf(P_n).
\]
Therefore, if
\[
\mathcal{A}(T)\leq\mathcal{A}(P_n)
\]
holds, then
\[
HT(T)\leq HT(P_n)
\]
also follows.

We obtain two analytic results supporting this conjecture.
First, we show that if $\{T_n\}$ is a family of trees satisfying
\[
\operatorname{diam}(T_n)=o(n),
\]
then
\[
\mathcal{A}(T_n)<\mathcal{A}(P_n)
\]
for all sufficiently large $n$.
The same condition also implies
\[
HT(T_n)<HT(P_n)
\]
for all sufficiently large $n$.
Second, we prove the conjectured inequality explicitly for starlike trees
whose arms have length at most $3$ when $n\geq13$.

Our principal question is the stronger family of inequalities
$D_k(T)\leq D_k(P_n)$, where $D_k$ is the sum of the $k$ largest
transmissions minus the sum of the $k$ smallest.
We prove the cases $k=1,2$ in every admissible order and show that
equality for $k=2$ characterizes the path when $n\geq4$
(Lemma~\ref{lem:partial-sum-rigidity}).
Consequently, the full family of inequalities implies the earlier
path maximum conjecture, including uniqueness.
We verify both conjectures for all non-isomorphic trees of orders
$2$ through $15$ and provide the enumeration code and results.

The paper is organized as follows.
In Section~\ref{sec:preliminaries}, we give the necessary preliminaries,
and in Section~\ref{sec:asymmetry}, we present basic properties of the
hitting-time asymmetry index.
In Section~\ref{sec:trees-tti}, we study the relation between the
total transmission irregularity number and the Mostar index for trees.
We then consider bounds for trees and structural representations in terms of
transmissions. Finally, we study the path maximum conjecture, prove it
asymptotically for families of trees of sublinear diameter and explicitly for
a class of starlike trees, and give computational verification for trees of
order at most $15$.

\section{Preliminaries}
\label{sec:preliminaries}

Throughout this paper, let $G=(V,E)$ be a finite connected simple graph with
$n\geq2$ vertices and $m$ edges.
Let $P_n$ and $S_n$ denote the path and the star on $n$ vertices, respectively.
For a vertex $u\in V$, let $d(u)$ denote its degree, and consider a simple
random walk on $G$.

For a vertex $v\in V$, let
\[
T_v=\inf\{t\geq0:X_t=v\}
\]
be the first hitting time of $v$, and define
\[
H_{uv}=\mathbb{E}_u[T_v].
\]
Thus, $H_{uv}$ is the expected time until a random walk starting from $u$
first reaches $v$.

In what follows, a sum over $\{u,v\}\subseteq V$ is taken over all unordered
pairs of distinct vertices.
When each edge is regarded as a unit resistor, let $R_G(u,v)$ denote the
effective resistance between vertices $u$ and $v$.
The Kirchhoff index of $G$ is defined by
\[
Kf(G)
=
\sum_{\{u,v\}\subseteq V}
R_G(u,v).
\]

The following commute time identity gives a relation between hitting times and
effective resistance.

\begin{theorem}[\cite{ChandraEtAl1989,Tetali1991}]
\label{thm:commute}
For any $u,v\in V$,
\[
H_{uv}+H_{vu}
=
2mR_G(u,v).
\]
\end{theorem}

We also use the following formula due to Tetali.

\begin{theorem}[\cite{Tetali1991}, Theorem~1]
\label{thm:tetali}
For any $u,v\in V$,
\[
H_{uv}
=
mR_G(u,v)
+
\frac{1}{2}
\sum_{x\in V}
d(x)
\bigl(
R_G(v,x)-R_G(u,x)
\bigr).
\]
\end{theorem}

For each $u\in V$, define the degree-weighted resistance sum by
\[
R_d(u)
=
\sum_{x\in V}
d(x)R_G(u,x).
\]
By Theorem~\ref{thm:tetali},
\[
H_{uv}
=
mR_G(u,v)
+
\frac{1}{2}
\bigl(
R_d(v)-R_d(u)
\bigr).
\]
Therefore,
\[
H_{uv}-H_{vu}
=
R_d(v)-R_d(u).
\]

Let $d_G(u,v)$ denote the graph distance between vertices $u$ and $v$.
The transmission of a vertex $u$ is defined by
\[
\operatorname{Tr}_G(u)
=
\sum_{x\in V}
d_G(u,x).
\]
The Wiener index is given by
\[
W(G)
=
\sum_{\{u,v\}\subseteq V}
d_G(u,v)
=
\frac{1}{2}
\sum_{u\in V}
\operatorname{Tr}_G(u).
\]
In particular, if $T$ is a tree, then
\[
R_T(u,v)=d_T(u,v),
\]
and hence
\[
Kf(T)=W(T).
\]

\section{The hitting-time asymmetry index}
\label{sec:asymmetry}

In our previous work \cite{TamuraPalaciosPetojevic2026}, we introduced the following quantity as the asymmetry term appearing in the decomposition of the hitting time index.

\begin{definition}
\label{def:asymmetry}
For a connected graph $G=(V,E)$, define
\[
\mathcal{A}(G)
=
\frac{1}{2}
\sum_{\{u,v\}\subseteq V}
|H_{uv}-H_{vu}|.
\]
We call $\mathcal{A}(G)$ the hitting-time asymmetry index of $G$.
\end{definition}

From the identity obtained in the preliminaries,
\[
H_{uv}-H_{vu}
=
R_d(v)-R_d(u),
\]
we immediately obtain the following resistance representation.

\begin{proposition}[\cite{TamuraPalaciosPetojevic2026}]
\label{prop:asymmetry-resistance}
For every connected graph $G$,
\[
\mathcal{A}(G)
=
\frac{1}{2}
\sum_{\{u,v\}\subseteq V}
|R_d(u)-R_d(v)|.
\]
\end{proposition}

\begin{proof}
For any $u,v\in V$,
\[
|H_{uv}-H_{vu}|
=
|R_d(v)-R_d(u)|.
\]
Substituting this into Definition~\ref{def:asymmetry} gives the result.
\end{proof}

Thus, $\mathcal{A}(G)$ can be regarded as a quantity measuring the variation
of the degree-weighted resistance sums $R_d(u)$ over the vertices.
In particular, we have the following characterization.

\begin{corollary}
\label{cor:A-zero}
For a connected graph $G$, the following conditions are equivalent.
\begin{enumerate}
\item $\mathcal{A}(G)=0$.
\item $H_{uv}=H_{vu}$ for all $u,v\in V$.
\item $R_d(u)$ is constant over all $u\in V$.
\end{enumerate}
\end{corollary}

\begin{proof}
By Definition~\ref{def:asymmetry}, $(1)$ and $(2)$ are equivalent.
Also,
\[
H_{uv}-H_{vu}
=
R_d(v)-R_d(u),
\]
so $(2)$ and $(3)$ are equivalent.
\end{proof}

Palacios \cite{Palacios2025} called a graph satisfying
\[
H_{uv}=H_{vu}
\]
for every pair of vertices $u,v$ a highly symmetric graph.
Therefore, by Corollary~\ref{cor:A-zero},
\[
\mathcal{A}(G)=0
\]
if and only if $G$ is highly symmetric.

The hitting time index introduced by Palacios \cite{Palacios2025} is defined by
\[
HT(G)
=
\sum_{\{u,v\}\subseteq V}
\max\{H_{uv},H_{vu}\}.
\]
The hitting-time asymmetry index connects the hitting time index and the
Kirchhoff index as follows.

\begin{proposition}[\cite{TamuraPalaciosPetojevic2026}, Theorem~3.1]
\label{prop:HT-decomposition}
For every connected graph $G$,
\[
HT(G)
=
mKf(G)+\mathcal{A}(G).
\]
\end{proposition}

\begin{proof}
For any $u,v\in V$,
\[
\max\{H_{uv},H_{vu}\}
=
\frac{H_{uv}+H_{vu}}{2}
+
\frac{|H_{uv}-H_{vu}|}{2}.
\]
By Theorem~\ref{thm:commute},
\[
\frac{H_{uv}+H_{vu}}{2}
=
mR_G(u,v).
\]
Therefore, summing over all unordered pairs $\{u,v\}$ gives
\[
HT(G)
=
mKf(G)+\mathcal{A}(G).
\]
\end{proof}

In this decomposition, $mKf(G)$ corresponds to the symmetric part determined
by the commute time identity, while $\mathcal{A}(G)$ represents the asymmetric
part arising from the difference between the two directed hitting times.

\begin{remark}
\label{rem:discriminating-power}
The graph invariant $\mathcal{A}(G)$ does not necessarily have high
discriminating power by itself.
Indeed, by Corollary~\ref{cor:A-zero}, for every highly symmetric graph $G$,
\[
\mathcal{A}(G)=0,
\]
and hence non-isomorphic graphs may have the same value.
Examples of highly symmetric graphs include vertex-transitive graphs,
regular edge-transitive graphs, and distance-regular graphs.

On the other hand, from the decomposition
\[
HT(G)=mKf(G)+\mathcal{A}(G),
\]
if two graphs with the same number of edges satisfy
\[
Kf(G_1)=Kf(G_2)
\]
and
\[
\mathcal{A}(G_1)\neq\mathcal{A}(G_2),
\]
then
\[
HT(G_1)\neq HT(G_2).
\]
Thus, $\mathcal{A}(G)$ can be regarded as a quantity that captures
asymmetry information about hitting times that is not contained in the Kirchhoff index.

For example, consider the two non-isomorphic trees $G_1$ and $G_2$ on seven
vertices shown in Figure~\ref{fig:two-trees}.
The tree $G_1$ is obtained by attaching three branches of length $1$ and one
branch of length $3$ to a central vertex.
The tree $G_2$ is obtained from an edge $uv$ by attaching one branch of length
$1$ and one branch of length $2$ to $u$, and two leaves to $v$.

\begin{figure}[h]
\centering
\includegraphics[width=0.55\textwidth]{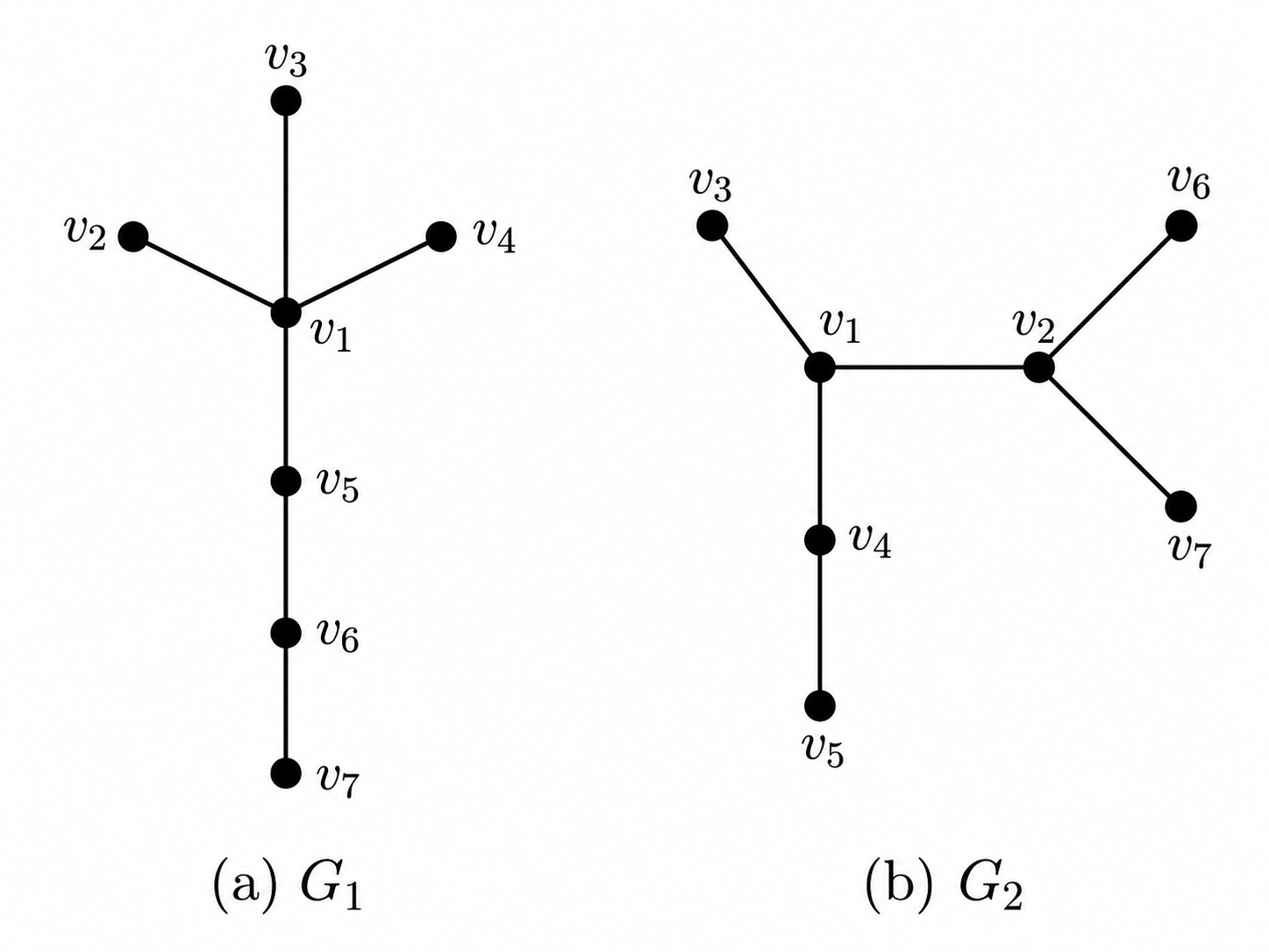}
\caption{Two non-isomorphic trees $G_1$ and $G_2$ on seven vertices
appearing in Remark~\ref{rem:discriminating-power}. They satisfy
$Kf(G_1)=Kf(G_2)$, while
$\mathcal{A}(G_1)\neq\mathcal{A}(G_2)$.}
\label{fig:two-trees}
\end{figure}

For these trees,
\[
Kf(G_1)=Kf(G_2)=46,
\]
while
\[
\mathcal{A}(G_1)=72,
\qquad
\mathcal{A}(G_2)=74.
\]
Therefore,
\[
HT(G_1)=348,
\qquad
HT(G_2)=350.
\]
Thus, in this example, the two trees cannot be distinguished by the Kirchhoff
index, but they can be distinguished by the hitting time index because of the
difference in the asymmetry term $\mathcal{A}$.
\end{remark}

\begin{remark}
\label{rem:decomposition-unicyclic}
The decomposition formula can also simplify extremal problems for
the hitting time index when corresponding results for the Kirchhoff
index are known.

For example, let $G$ be a unicyclic graph of order $n\leq 8$.
Since every unicyclic graph of order $n$ has exactly $n$ edges,
\[
HT(G)
=
nKf(G)+\mathcal{A}(G)
\geq
nKf(G).
\]

For a fixed cycle length $\ell$, Yang and Jiang
\cite[Theorem~3.4]{YangJiang2008} 
showed that the minimum Kirchhoff index among
$n$-vertex unicyclic graphs with unique cycle $C_\ell$ is attained by
$S_n^\ell$, the graph obtained from $C_\ell$ by attaching
$n-\ell$ pendant vertices to one vertex of the cycle.
They also obtained
\[
Kf(S_n^\ell)
=
\frac{\ell^3-\ell}{12}
+
(n-\ell)^2
+
\frac{(n-\ell)(\ell^2-1)}{6}
+
(n-\ell)(\ell-1).
\]
Subtracting the Kirchhoff index of the cycle,
\[
Kf(C_n)=\frac{n^3-n}{12},
\]
from the above formula gives
\[
\begin{aligned}
Kf(S_n^\ell)-Kf(C_n)
&=
\frac{(n-\ell)
\bigl(
\ell^2-n\ell-n^2+12n-13
\bigr)}{12}.
\end{aligned}
\]
For $3\leq n\leq8$, we have
\[
\ell^2-n\ell-n^2+12n-13
=
\left(\ell-\frac{n}{2}\right)^2
-\frac{5n^2}{4}+12n-13.
\]
Moreover,
\[
-\frac{5n^2}{4}+12n-13>0
\qquad
(3\leq n\leq8).
\]
Hence
\[
Kf(S_n^\ell)-Kf(C_n)\geq0
\]
for every
\[
3\leq\ell\leq n\leq8.
\]
Equality holds only when $\ell=n$.
Therefore,
\[
Kf(G)\geq Kf(C_n).
\]
For $n=8$, this conclusion differs from the global classification
stated in \cite[Theorem~4.3]{YangJiang2008}, which includes $S_8^4$
among the minimizers. Indeed, the formulas above give
\[
Kf(C_8)=\frac{8^3-8}{12}=42
<43=Kf(S_8^4).
\]
Thus the order-$8$ case of that classification requires correction.
Our argument uses the fixed-cycle-length result of their Theorem~3.4
and the explicit comparison above.

Consequently,
\[
HT(G)
\geq
nKf(C_n).
\]
Since $C_n$ is highly symmetric,
\[
\mathcal{A}(C_n)=0,
\]
and hence
\[
HT(C_n)=nKf(C_n).
\]
Consequently,
\[
HT(G)\geq HT(C_n).
\]
Thus, once the corresponding Kirchhoff-index extremal result is known,
the hitting-time extremal result follows directly from the decomposition,
without computing individual hitting times.
\end{remark}

\section{Total transmission irregularity and the Mostar index for trees}
\label{sec:trees-tti}

In this section, we clarify the relation between the hitting-time asymmetry
index and the total transmission irregularity number for trees.
We also derive its relation with the Mostar index.

For a general graph, the degree-weighted resistance sum $R_d(u)$ and the usual
transmission are different quantities.
For trees, effective resistance coincides with graph distance.
The following relation is Lemma~4.1 of
Georgakopoulos and Wagner~\cite{GeorgakopoulosWagner2017};
we include a proof for completeness.

\begin{lemma}
\label{lem:Rd-transmission}
Let $T$ be a tree of order $n$.
For any $u\in V(T)$,
\[
R_d(u)
=
2\operatorname{Tr}_T(u)-(n-1).
\]
\end{lemma}

\begin{proof}
Since effective resistance coincides with graph distance on a tree,
\[
R_d(u)
=
\sum_{x\in V(T)}
d(x)d_T(u,x).
\]
By assigning each term $d(x)d_T(u,x)$ to the edges incident with $x$, we obtain
\[
R_d(u)
=
\sum_{xy\in E(T)}
\bigl(
d_T(u,x)+d_T(u,y)
\bigr).
\]
For each edge $xy\in E(T)$, let $y$ be the endpoint farther from $u$.
Since there is a unique path from $u$ to each vertex in a tree,
\[
d_T(u,y)=d_T(u,x)+1.
\]
Therefore,
\[
d_T(u,x)+d_T(u,y)
=
2d_T(u,y)-1.
\]
Now regard $T$ as a rooted tree with root $u$.
Each vertex $y\neq u$ appears exactly once as the endpoint farther from $u$
in the above edge sum.
Hence,
\[
\begin{aligned}
R_d(u)
&=
2\sum_{y\in V(T)\setminus\{u\}}d_T(u,y)
-
|E(T)|\\
&=
2\operatorname{Tr}_T(u)-(n-1).
\end{aligned}
\]
Here we used $d_T(u,u)=0$ and $|E(T)|=n-1$.
\end{proof}

Georgakopoulos and Wagner~\cite[Lemma~4.2]{GeorgakopoulosWagner2017}
give the tree hitting-time formula
\[
H_{uv}=(n-1)d_T(u,v)
+\operatorname{Tr}_T(v)-\operatorname{Tr}_T(u).
\]
Subtracting the formula with $u$ and $v$ interchanged gives the
following corollary. It also follows from
Lemma~\ref{lem:Rd-transmission} and Tetali's formula.

\begin{corollary}
\label{cor:hitting-transmission}
Let $T$ be a tree.
For any $u,v\in V(T)$,
\[
H_{uv}-H_{vu}
=
2\bigl(
\operatorname{Tr}_T(v)-\operatorname{Tr}_T(u)
\bigr).
\]
\end{corollary}

\begin{proof}
Applying Lemma~\ref{lem:Rd-transmission} to the identity
\[
H_{uv}-H_{vu}
=
R_d(v)-R_d(u)
\]
obtained in the preliminaries, we have
\[
\begin{aligned}
H_{uv}-H_{vu}
&=
\bigl(
2\operatorname{Tr}_T(v)-(n-1)
\bigr)
-
\bigl(
2\operatorname{Tr}_T(u)-(n-1)
\bigr)\\
&=
2\bigl(
\operatorname{Tr}_T(v)-\operatorname{Tr}_T(u)
\bigr).
\end{aligned}
\]
\end{proof}

The total transmission irregularity number introduced by
Azari~\cite{Azari2025} is defined by
\[
TTI(G)
=
\sum_{\{u,v\}\subseteq V(G)}
\left|
\operatorname{Tr}_G(u)-\operatorname{Tr}_G(v)
\right|.
\]
Consequently, the following identification is an immediate consequence
of the classical tree hitting-time formula above and the definition of
$TTI$. We record it for use in the subsequent comparisons.

\begin{theorem}
\label{thm:A-TTI}
For every tree $T$,
\[
\mathcal{A}(T)=TTI(T).
\]
\end{theorem}

\begin{proof}
By Corollary~\ref{cor:hitting-transmission}, for any $u,v\in V(T)$,
\[
|H_{uv}-H_{vu}|
=
2
\left|
\operatorname{Tr}_T(u)-\operatorname{Tr}_T(v)
\right|.
\]
Therefore,
\[
\begin{aligned}
\mathcal{A}(T)
&=
\frac{1}{2}
\sum_{\{u,v\}\subseteq V(T)}
|H_{uv}-H_{vu}|\\
&=
\sum_{\{u,v\}\subseteq V(T)}
\left|
\operatorname{Tr}_T(u)-\operatorname{Tr}_T(v)
\right|\\
&=
TTI(T).
\end{aligned}
\]
\end{proof}

Thus, for trees, the asymmetry of hitting times in a random walk and the
irregularity of transmissions are measured by the same graph invariant.

Also, Proposition~\ref{prop:HT-decomposition} together with $Kf(T)=W(T)$
gives the following relation.

\begin{corollary}
\label{cor:HT-TTI}
Let $T$ be a tree of order $n$.
Then
\[
HT(T)
=
(n-1)W(T)+TTI(T).
\]
\end{corollary}

\begin{proof}
A tree $T$ has $n-1$ edges, and $Kf(T)=W(T)$.
Therefore, by Proposition~\ref{prop:HT-decomposition} and
Theorem~\ref{thm:A-TTI},
\[
\begin{aligned}
HT(T)
&=
(n-1)Kf(T)+\mathcal{A}(T)\\
&=
(n-1)W(T)+TTI(T).
\end{aligned}
\]
\end{proof}

Next, we consider the relation with the Mostar index.
Do\v{s}li\'c et al.~\cite{DoslicEtAl2018} introduced the Mostar index,
which measures the distance-unbalancedness of a graph.
For distinct vertices $u,v\in V(G)$, define
\[
n_G(u,v)
=
\left|
\left\{
x\in V(G):
d_G(x,u)<d_G(x,v)
\right\}
\right|.
\]
Thus, $n_G(u,v)$ is the number of vertices that are closer to $u$ than to $v$.

The Mostar index of a connected graph $G$ is defined by
\[
Mo(G)
=
\sum_{uv\in E(G)}
\left|
n_G(u,v)-n_G(v,u)
\right|.
\]
For an edge $uv\in E(G)$, it is known that
\[
\operatorname{Tr}_G(u)-\operatorname{Tr}_G(v)
=
n_G(v,u)-n_G(u,v).
\]
Therefore \cite{AlizadehXuKlavzar2021},
\[
Mo(G)
=
\sum_{uv\in E(G)}
\left|
\operatorname{Tr}_G(u)-\operatorname{Tr}_G(v)
\right|.
\]
The right-hand side has also been studied as transmission irregularity.
On the other hand, $TTI(G)$ introduced by Azari~\cite{Azari2025} extends this
sum from adjacent vertex pairs to all unordered vertex pairs.
Thus, $Mo(G)$ is exactly the part of $TTI(G)$ arising from adjacent vertex pairs.
This observation immediately gives the following decomposition.

\begin{proposition}
\label{prop:TTI-Mostar}
For every connected graph $G$,
\[
TTI(G)
=
Mo(G)
+
\sum_{\substack{\{u,v\}\subseteq V(G)\\
uv\notin E(G)}}
\left|
\operatorname{Tr}_G(u)
-
\operatorname{Tr}_G(v)
\right|.
\]
In particular,
\[
TTI(G)\geq Mo(G).
\]
\end{proposition}

\begin{proof}
Dividing the unordered vertex pairs in the definition of $TTI(G)$ into
adjacent and nonadjacent pairs, we obtain
\[
\begin{aligned}
TTI(G)
&=
\sum_{uv\in E(G)}
\left|
\operatorname{Tr}_G(u)-\operatorname{Tr}_G(v)
\right|
+
\sum_{\substack{\{u,v\}\subseteq V(G)\\
uv\notin E(G)}}
\left|
\operatorname{Tr}_G(u)
-
\operatorname{Tr}_G(v)
\right|.
\end{aligned}
\]
The first term is equal to $Mo(G)$, and the result follows.
\end{proof}

By Theorem~\ref{thm:A-TTI} and Proposition~\ref{prop:TTI-Mostar}, we obtain
the following relation between the hitting-time asymmetry index and the
Mostar index for trees.

\begin{corollary}
\label{cor:A-Mostar}
Let $T$ be a tree of order $n\geq3$.
Then
\[
\mathcal{A}(T)
=
Mo(T)
+
\sum_{\substack{\{u,v\}\subseteq V(T)\\
uv\notin E(T)}}
\left|
\operatorname{Tr}_T(u)
-
\operatorname{Tr}_T(v)
\right|.
\]
In particular,
\[
\mathcal{A}(T)\geq Mo(T).
\]
Moreover,
\[
\mathcal{A}(T)=Mo(T)
\]
holds if and only if
\[
T\cong S_n.
\]
\end{corollary}

\begin{proof}
By Theorem~\ref{thm:A-TTI},
\[
\mathcal{A}(T)=TTI(T).
\]
Therefore, Proposition~\ref{prop:TTI-Mostar} gives
\[
\mathcal{A}(T)
=
Mo(T)
+
\sum_{\substack{\{u,v\}\subseteq V(T)\\
uv\notin E(T)}}
\left|
\operatorname{Tr}_T(u)
-
\operatorname{Tr}_T(v)
\right|.
\]
Hence,
\[
\mathcal{A}(T)\geq Mo(T).
\]

First, suppose that $T\cong S_n$.
Every nonadjacent pair of vertices in $S_n$ consists of two leaves, and any
two leaves have the same transmission.
Therefore,
\[
\mathcal{A}(S_n)=Mo(S_n).
\]

Conversely, suppose that $T\not\cong S_n$.
Then $\operatorname{diam}(T)\geq3$.
Let
\[
v_0,v_1,v_2,\ldots,v_d
\]
be a diametral path of $T$, and let $s$ be the number of vertices in the
component containing $v_0$ after deleting the edge $v_1v_2$.
Since $v_0$ is a leaf and $d\geq3$,
\[
2\leq s\leq n-2.
\]

In general, let $xy$ be an edge of a tree $T$, and suppose that the component
containing $x$ after deleting $xy$ has $r$ vertices.
When moving from $x$ to $y$, the distances to these $r$ vertices increase by
$1$, while the distances to the remaining $n-r$ vertices decrease by $1$.
Therefore,
\[
\operatorname{Tr}_T(y)
-
\operatorname{Tr}_T(x)
=
2r-n.
\]

Applying this to the edge $v_0v_1$, since $v_0$ is a leaf, we obtain
\[
\operatorname{Tr}_T(v_1)
-
\operatorname{Tr}_T(v_0)
=
2-n.
\]
Applying it to the edge $v_1v_2$, we obtain
\[
\operatorname{Tr}_T(v_2)
-
\operatorname{Tr}_T(v_1)
=
2s-n.
\]
Therefore,
\[
\operatorname{Tr}_T(v_2)
-
\operatorname{Tr}_T(v_0)
=
2(s+1-n)
\leq
-2.
\]
Hence,
\[
\operatorname{Tr}_T(v_2)
\neq
\operatorname{Tr}_T(v_0).
\]
On the other hand,
\[
d_T(v_0,v_2)=2,
\]
so $v_0v_2\notin E(T)$.
Thus, there is a positive contribution from a nonadjacent vertex pair, and hence
\[
\mathcal{A}(T)>Mo(T).
\]
Therefore, equality holds if and only if
\[
T\cong S_n.
\]
\end{proof}

\section{Bounds and extremal problems for trees}
\label{sec:extremal-trees}

By Theorem~\ref{thm:A-TTI}, studying the hitting-time asymmetry index for trees
is equivalent to studying the TTI number.

\begin{theorem}[\cite{TamuraPalaciosPetojevic2026}, Theorem~5.1]
\label{thm:lower-bound}
Let $T$ be a tree of order $n\geq3$.
Then
\[
\mathcal{A}(T)
\geq
(n-1)(n-2).
\]
Moreover, equality holds if and only if
\[
T\cong S_n.
\]
\end{theorem}

By Theorem~\ref{thm:A-TTI}, this lower bound can also be interpreted as an extremal result for the TTI number of trees.
Azari~\cite{Azari2025} proposed extremal problems for $TTI$ on several classes of graphs, including trees, as open problems.
Thus, we obtain the following corollary.

\begin{corollary}
\label{cor:TTI-min-tree}
Let $T$ be a tree of order $n\geq3$.
Then
\[
TTI(T)
\geq
(n-1)(n-2).
\]
Moreover, equality holds if and only if
\[
T\cong S_n.
\]
Therefore, $S_n$ is the unique tree minimizing $TTI$ among all trees of order $n$.
\end{corollary}

\begin{proof}
This follows immediately from Theorem~\ref{thm:A-TTI} and Theorem~\ref{thm:lower-bound}.
\end{proof}

\begin{remark}
\label{rem:HT-star-min}
As shown in our previous work \cite{TamuraPalaciosPetojevic2026},
the star $S_n$ also uniquely minimizes the hitting time index among
all trees of order $n$.
The decomposition formula gives a short way to recover this result.
Indeed, for every tree $T$ of order $n$,
\[
HT(T)=(n-1)Kf(T)+\mathcal{A}(T).
\]
Since the star $S_n$ uniquely minimizes the Kirchhoff index among
trees of fixed order and, by Theorem~\ref{thm:lower-bound},
\[
\mathcal{A}(T)\geq\mathcal{A}(S_n),
\]
we obtain
\[
\begin{aligned}
HT(T)
&=(n-1)Kf(T)+\mathcal{A}(T)\\
&\geq
(n-1)Kf(S_n)+\mathcal{A}(S_n)\\
&=HT(S_n).
\end{aligned}
\]
Thus, the decomposition provides another direct derivation of the
known extremal result for the hitting time index.
\end{remark}

Next, we turn to the corresponding maximum problem and recall the formula for the path.
This formula was obtained for $\mathcal{A}(P_n)$ in our previous work
\cite{TamuraPalaciosPetojevic2026}, Theorem~6.1.
On the other hand, Azari~\cite{Azari2025}, Lemma~1 gives the same formula for $TTI(P_n)$, and the two quantities coincide by Theorem~\ref{thm:A-TTI}.

\begin{proposition}[\cite{TamuraPalaciosPetojevic2026}, Theorem~6.1]
\label{prop:path-A}
Let $n\geq2$.
Then
\[
\mathcal{A}(P_n)
=
\begin{cases}
\dfrac{n^2(n^2-4)}{24},
& n\text{ is even},\\[6pt]
\dfrac{(n^2-1)(n^2-3)}{24},
& n\text{ is odd}.
\end{cases}
\]
\end{proposition}

Next, we estimate the difference of transmissions between two vertices in an arbitrary tree.

The following estimate is the transmission form of the bounds
$d_T(u,v)^2\leq H_{uv}\leq d_T(u,v)(2(n-1)-d_T(u,v))$
in \cite[Theorem~7]{GeorgakopoulosWagner2017}, via their tree
hitting-time formula. We include a direct proof.

\begin{lemma}
\label{lem:transmission-difference}
Let $T$ be a tree of order $n$, and let $u,v\in V(T)$.
Put $d=d_T(u,v)$.
Then
\[
\left|
\operatorname{Tr}_T(u)
-
\operatorname{Tr}_T(v)
\right|
\leq
d(n-d-1).
\]
\end{lemma}

\begin{proof}
The case $d=0$ is trivial, so suppose that $d\geq1$.
Let
\[
u=x_0,x_1,\ldots,x_d=v
\]
be the unique path from $u$ to $v$.
For each $1\leq i\leq d$, let $s_i$ be the number of vertices in the component containing $u$ after deleting the edge $x_{i-1}x_i$.

When moving from $x_{i-1}$ to $x_i$, the distances to these $s_i$ vertices increase by $1$, while the distances to the remaining $n-s_i$ vertices decrease by $1$.
Therefore,
\[
\begin{aligned}
\operatorname{Tr}_T(x_i)
-
\operatorname{Tr}_T(x_{i-1})
&=
s_i-(n-s_i)\\
&=
2s_i-n.
\end{aligned}
\]
Summing this over $i=1,\ldots,d$, we obtain
\[
\operatorname{Tr}_T(v)-\operatorname{Tr}_T(u)
=
2\sum_{i=1}^{d}s_i-dn.
\]

As we move along the path from $u$ to $v$, the number of vertices in the component containing $u$ strictly increases.
Hence,
\[
1\leq s_1<s_2<\cdots<s_d\leq n-1.
\]
Thus, $s_1,\ldots,s_d$ are distinct integers chosen from $1,\ldots,n-1$, and
\[
\sum_{i=1}^{d}s_i
\geq
1+2+\cdots+d
=
\frac{d(d+1)}{2}.
\]
Similarly,
\[
\begin{aligned}
\sum_{i=1}^{d}s_i
&\leq
(n-d)+(n-d+1)+\cdots+(n-1)\\
&=
dn-\frac{d(d+1)}{2}.
\end{aligned}
\]
Therefore,
\[
\begin{aligned}
\operatorname{Tr}_T(v)-\operatorname{Tr}_T(u)
&\geq
d(d+1)-dn\\
&=
-d(n-d-1)
\end{aligned}
\]
and
\[
\begin{aligned}
\operatorname{Tr}_T(v)-\operatorname{Tr}_T(u)
&\leq
2dn-d(d+1)-dn\\
&=
d(n-d-1).
\end{aligned}
\]
Hence,
\[
\left|
\operatorname{Tr}_T(u)-\operatorname{Tr}_T(v)
\right|
\leq
d(n-d-1).
\]
\end{proof}

Summing this lemma over all pairs of vertices gives the following upper bound.

\begin{theorem}
\label{thm:A-upper-W}
Let $T$ be a tree of order $n$.
Then
\[
\mathcal{A}(T)
\leq
\sum_{\{u,v\}\subseteq V(T)}
d_T(u,v)
\bigl(
n-d_T(u,v)-1
\bigr).
\]
Therefore,
\[
\mathcal{A}(T)
\leq
(n-1)W(T)-W_2(T),
\]
where
\[
W_2(T)
=
\sum_{\{u,v\}\subseteq V(T)}
d_T(u,v)^2.
\]
\end{theorem}

\begin{proof}
By Theorem~\ref{thm:A-TTI} and Lemma~\ref{lem:transmission-difference}, for each pair of vertices $\{u,v\}$,
\[
\left|
\operatorname{Tr}_T(u)-\operatorname{Tr}_T(v)
\right|
\leq
d_T(u,v)
\bigl(
n-d_T(u,v)-1
\bigr).
\]
Therefore,
\[
\begin{aligned}
\mathcal{A}(T)
&=
\sum_{\{u,v\}\subseteq V(T)}
\left|
\operatorname{Tr}_T(u)-\operatorname{Tr}_T(v)
\right|\\
&\leq
\sum_{\{u,v\}\subseteq V(T)}
d_T(u,v)
\bigl(
n-d_T(u,v)-1
\bigr)\\
&=
(n-1)
\sum_{\{u,v\}\subseteq V(T)}
d_T(u,v)
-
\sum_{\{u,v\}\subseteq V(T)}
d_T(u,v)^2\\
&=
(n-1)W(T)-W_2(T).
\end{aligned}
\]
\end{proof}

The hyper-Wiener index~\cite{KleinEtAl1995} is defined by
\[
WW(T)
=
\frac{1}{2}
\sum_{\{u,v\}\subseteq V(T)}
\left(
d_T(u,v)+d_T(u,v)^2
\right).
\]
Then
\[
2WW(T)=W(T)+W_2(T).
\]
Therefore, Theorem~\ref{thm:A-upper-W} can also be written as follows.

\begin{corollary}
\label{cor:A-upper-WW}
For every tree $T$,
\[
\mathcal{A}(T)
\leq
nW(T)-2WW(T).
\]
\end{corollary}

\begin{proof}
Substitute
\[
W_2(T)=2WW(T)-W(T)
\]
into Theorem~\ref{thm:A-upper-W}.
\end{proof}

\begin{corollary}
\label{cor:HT-W-WW-sandwich}
Let $T$ be a tree of order $n$.
Then
\[
2WW(T)-W(T)
\leq
HT(T)
\leq
(2n-1)W(T)-2WW(T).
\]
\end{corollary}

\begin{proof}
It was proved in \cite{PalaciosTamuraWibergPetojevic2026} that
\[
HT(T)\geq W_2(T).
\]
Since
\[
2WW(T)=W(T)+W_2(T),
\]
we have
\[
W_2(T)=2WW(T)-W(T),
\]
and therefore
\[
HT(T)\geq2WW(T)-W(T).
\]

For the upper bound, by Corollary~\ref{cor:HT-TTI},
\[
HT(T)=(n-1)W(T)+\mathcal{A}(T).
\]
By Corollary~\ref{cor:A-upper-WW},
\[
\mathcal{A}(T)\leq nW(T)-2WW(T).
\]
Hence,
\[
\begin{aligned}
HT(T)
&\leq
(n-1)W(T)+nW(T)-2WW(T)\\
&=
(2n-1)W(T)-2WW(T).
\end{aligned}
\]
\end{proof}

\section{Structural representations in terms of transmissions}
\label{sec:transmission-structure}

We first recall tree specializations of the ordered-gap formula and
range bound in \cite[Proposition~4.1 and Theorem~4.1]{TamuraPalaciosPetojevic2026}.
By Lemma~\ref{lem:Rd-transmission}, substituting
$R_d(v)=2\operatorname{Tr}_T(v)-(n-1)$ gives the formulas below.
We record short proofs and then turn to the partial-sum representation.

\begin{lemma}
\label{lem:sorted-gap}
For real numbers $a_1\leq a_2\leq\cdots\leq a_n$,
\[
\sum_{1\leq i<j\leq n}(a_j-a_i)
=\sum_{k=1}^{n-1}k(n-k)(a_{k+1}-a_k).
\]
\end{lemma}

\begin{proof}
Expand $a_j-a_i=\sum_{k=i}^{j-1}(a_{k+1}-a_k)$.
For fixed $k$, the gap $a_{k+1}-a_k$ occurs for exactly the
$k(n-k)$ pairs satisfying $i\leq k<j$.
\end{proof}

\begin{theorem}
\label{thm:A-sorted-gap}
Let $T$ be a tree of order $n$, with ordered transmissions
$t_1\leq\cdots\leq t_n$. Then
\[
\mathcal{A}(T)=\sum_{i=1}^{n-1}i(n-i)(t_{i+1}-t_i).
\]
\end{theorem}

\begin{proof}
Apply Lemma~\ref{lem:sorted-gap} to
$\mathcal{A}(T)=\sum_{i<j}(t_j-t_i)$, using
Theorem~\ref{thm:A-TTI}. Equivalently, this is the tree specialization
of \cite[Proposition~4.1]{TamuraPalaciosPetojevic2026}.
\end{proof}

\begin{corollary}
\label{cor:A-transmission-range}
With the same notation,
\[
\mathcal{A}(T)\leq
\left\lfloor\frac{n^2}{4}\right\rfloor(t_n-t_1).
\]
\end{corollary}

\begin{proof}
Use $i(n-i)\leq\lfloor n^2/4\rfloor$ and
$\sum_{i=1}^{n-1}(t_{i+1}-t_i)=t_n-t_1$ in
Theorem~\ref{thm:A-sorted-gap}.
This also follows directly from
\cite[Theorem~4.1]{TamuraPalaciosPetojevic2026}.
\end{proof}

Let the distinct transmission values appearing in $T$ be
\[
a_0<a_1<\cdots<a_s,
\]
and put
\[
m_i
=
\left|
\left\{
v\in V(T):
\operatorname{Tr}_T(v)=a_i
\right\}
\right|.
\]
Also, define
\[
M_i
=
\sum_{j=0}^{i}m_j
\qquad
(0\leq i\leq s).
\]

\begin{corollary}
\label{cor:A-level-gap}
With the notation above,
\[
\mathcal{A}(T)
=
\sum_{i=0}^{s-1}
(a_{i+1}-a_i)M_i(n-M_i).
\]
\end{corollary}

\begin{proof}
In Theorem~\ref{thm:A-sorted-gap}, the difference $t_{j+1}-t_j$ is positive only when it corresponds to a boundary between two consecutive distinct transmission values $a_i$ and $a_{i+1}$.
Since the number of vertices with transmission at most $a_i$ is
\[
m_0+m_1+\cdots+m_i=M_i,
\]
this boundary lies between the $M_i$-th and $(M_i+1)$-st terms of the ordered sequence $t_1,\ldots,t_n$.
Therefore, the corresponding term in Theorem~\ref{thm:A-sorted-gap} is
\[
M_i(n-M_i)(a_{i+1}-a_i).
\]
Summing over $i=0,\ldots,s-1$ gives
\[
\mathcal{A}(T)
=
\sum_{i=0}^{s-1}
(a_{i+1}-a_i)M_i(n-M_i).
\]
\end{proof}

Next, we use the difference between groups of vertices with small and large transmissions.
For $1\leq k\leq\lfloor n/2\rfloor$, define
\[
D_k(T)
=
\sum_{i=n-k+1}^{n}t_i
-
\sum_{i=1}^{k}t_i.
\]
Thus, $D_k(T)$ is the difference between the sum of the $k$ largest transmissions and the sum of the $k$ smallest transmissions.

\begin{theorem}
\label{thm:A-Dk}
Let $T$ be a tree of order $n$.
If $n=2m$, then
\[
\mathcal{A}(T)
=
D_m(T)
+
2\sum_{k=1}^{m-1}D_k(T).
\]
If $n=2m+1$, then
\[
\mathcal{A}(T)
=
2\sum_{k=1}^{m}D_k(T).
\]
\end{theorem}

\begin{proof}
Arrange the transmissions as
\[
t_1\leq t_2\leq\cdots\leq t_n.
\]
By Theorem~\ref{thm:A-TTI},
\[
\mathcal{A}(T)
=
\sum_{1\leq i<j\leq n}(t_j-t_i).
\]
For a fixed $i$, the term $t_i$ appears $i-1$ times with a positive sign and $n-i$ times with a negative sign.
Therefore, the coefficient of $t_i$ is
\[
(i-1)-(n-i)=2i-n-1,
\]
and hence
\[
\mathcal{A}(T)
=
\sum_{i=1}^{n}(2i-n-1)t_i.
\]

First, suppose that $n=2m$.
Pairing the $i$-th term with the $(2m+1-i)$-th term, we obtain
\[
\mathcal{A}(T)
=
\sum_{i=1}^{m}
(2m-2i+1)
(t_{2m+1-i}-t_i).
\]
On the other hand,
\[
D_k(T)
=
\sum_{i=1}^{k}
(t_{2m+1-i}-t_i).
\]
Therefore,
\[
\begin{aligned}
D_m(T)
+
2\sum_{k=1}^{m-1}D_k(T)
&=
\sum_{i=1}^{m}
(t_{2m+1-i}-t_i)
+
2\sum_{k=1}^{m-1}
\sum_{i=1}^{k}
(t_{2m+1-i}-t_i).
\end{aligned}
\]
For a fixed $i$, the term $t_{2m+1-i}-t_i$ appears once in the first term and $m-i$ times in the double sum, corresponding to $k=i,\ldots,m-1$.
Thus, its coefficient is
\[
1+2(m-i)=2m-2i+1.
\]
Hence,
\[
D_m(T)
+
2\sum_{k=1}^{m-1}D_k(T)
=
\mathcal{A}(T).
\]

Next, suppose that $n=2m+1$.
The coefficient of the middle term $t_{m+1}$ is $0$, and pairing symmetric terms gives
\[
\mathcal{A}(T)
=
2\sum_{i=1}^{m}
(m-i+1)
(t_{2m+2-i}-t_i).
\]
Also,
\[
D_k(T)
=
\sum_{i=1}^{k}
(t_{2m+2-i}-t_i).
\]
Therefore,
\[
2\sum_{k=1}^{m}D_k(T)
=
2\sum_{k=1}^{m}
\sum_{i=1}^{k}
(t_{2m+2-i}-t_i).
\]
For a fixed $i$, the term $t_{2m+2-i}-t_i$ appears $m-i+1$ times, corresponding to $k=i,\ldots,m$.
Hence,
\[
2\sum_{k=1}^{m}D_k(T)
=
2\sum_{i=1}^{m}
(m-i+1)
(t_{2m+2-i}-t_i)
=
\mathcal{A}(T).
\]
\end{proof}

\section{The path maximum conjecture}
\label{sec:path-conjecture}

By Theorem~\ref{thm:lower-bound}, the star $S_n$ uniquely minimizes
$\mathcal{A}(T)$ among all trees of fixed order.
For the maximum, we revisit the following conjecture, including its
uniqueness assertion, already stated in the conclusion of our earlier
paper~\cite{TamuraPalaciosPetojevic2026}.

\begin{conjecture}
\label{conj:path-max}
Let $T$ be a tree of order $n$.
Then
\[
\mathcal{A}(T)
\leq
\mathcal{A}(P_n).
\]
Moreover, equality holds if and only if
\[
T\cong P_n.
\]
\end{conjecture}

This conjecture also gives the following consequence for the hitting time index.
\begin{proposition}
\label{prop:A-implies-HT}
If Conjecture~\ref{conj:path-max} holds, then for every tree $T$ of order $n$,
\[
HT(T)\leq HT(P_n).
\]
Moreover, equality holds if and only if
\[
T\cong P_n.
\]
\end{proposition}

\begin{proof}
For every tree $T$ of order $n$, Proposition~\ref{prop:HT-decomposition} gives
\[
HT(T)
=
(n-1)Kf(T)+\mathcal{A}(T).
\]
Since $Kf(T)=W(T)$ for every tree $T$, and the path $P_n$ uniquely maximizes
the Wiener index among all trees of order $n$
\cite{EntringerJacksonSnyder1976}, we have
\[
Kf(T)\leq Kf(P_n).
\]
Also, by Conjecture~\ref{conj:path-max},
\[
\mathcal{A}(T)\leq\mathcal{A}(P_n).
\]
Therefore,
\[
\begin{aligned}
HT(T)
&=
(n-1)Kf(T)+\mathcal{A}(T)\\
&\leq
(n-1)Kf(P_n)+\mathcal{A}(P_n)\\
&=
HT(P_n).
\end{aligned}
\]

For equality to hold, equality must hold in both of the above inequalities.
In particular,
\[
Kf(T)=Kf(P_n).
\]
Since $P_n$ is the unique tree maximizing the Kirchhoff index,
\[
T\cong P_n.
\]
Conversely, equality clearly holds when $T\cong P_n$.
\end{proof}

Using an edge operation that increases the hitting time index,
Palacios and Petojevi\'c~\cite{PalaciosPetojevic2026} showed that
\[
HT(T)<HT(P_n)
\]
holds for several families of trees, including comb graphs, double broom graphs,
and certain starlike trees with arms of different lengths.
This provides further evidence for the corresponding general extremal problem.
By Theorem~\ref{thm:A-TTI}, Conjecture~\ref{conj:path-max} is equivalent to the conjecture that, for every tree $T$ of order $n$,
\[
TTI(T)\leq TTI(P_n),
\]
with equality if and only if
\[
T\cong P_n.
\]

By Proposition~\ref{prop:path-A}, this conjecture can be written explicitly as
\[
\mathcal{A}(T)
\leq
\begin{cases}
\dfrac{n^2(n^2-4)}{24},
& n\text{ is even},\\[6pt]
\dfrac{(n^2-1)(n^2-3)}{24},
& n\text{ is odd}.
\end{cases}
\]

We first show that Conjecture~\ref{conj:path-max} holds asymptotically
for every family of trees whose diameters are sublinear in their orders.

\begin{proposition}
\label{prop:path-max-small-diameter}
Let $\{T_n\}$ be a family of trees such that $T_n$ has order $n$, and put
\[
D_n=\operatorname{diam}(T_n).
\]
If
\[
D_n=o(n),
\]
then
\[
\mathcal{A}(T_n)<\mathcal{A}(P_n)
\]
for all sufficiently large $n$.
\end{proposition}

\begin{proof}
Let the transmissions of $T_n$ be arranged as
\[
t_1\leq t_2\leq\cdots\leq t_n.
\]
By Lemma~\ref{lem:transmission-difference}, for any distinct
$u,v\in V(T_n)$,
\[
\left|
\operatorname{Tr}_{T_n}(u)
-
\operatorname{Tr}_{T_n}(v)
\right|
\leq
d_{T_n}(u,v)
\bigl(
n-d_{T_n}(u,v)-1
\bigr).
\]
Since
\[
d_{T_n}(u,v)\leq D_n
\]
and
\[
n-d_{T_n}(u,v)-1\leq n-2,
\]
we obtain
\[
\left|
\operatorname{Tr}_{T_n}(u)
-
\operatorname{Tr}_{T_n}(v)
\right|
\leq
D_n(n-2).
\]
In particular,
\[
t_n-t_1\leq D_n(n-2).
\]

Therefore, by Corollary~\ref{cor:A-transmission-range},
\[
\begin{aligned}
\mathcal{A}(T_n)
&\leq
\left\lfloor\frac{n^2}{4}\right\rfloor
(t_n-t_1)\\
&\leq
\left\lfloor\frac{n^2}{4}\right\rfloor
D_n(n-2).
\end{aligned}
\]
Since $D_n=o(n)$, it follows that
\[
\mathcal{A}(T_n)=o(n^4).
\]

On the other hand, by Proposition~\ref{prop:path-A},
\[
\mathcal{A}(P_n)
\sim
\frac{n^4}{24}.
\]
Hence,
\[
\mathcal{A}(T_n)<\mathcal{A}(P_n)
\]
for all sufficiently large $n$.
\end{proof}

\begin{corollary}
\label{cor:HT-small-diameter}
Let $\{T_n\}$ be a family of trees such that $T_n$ has order $n$ and
\[
\operatorname{diam}(T_n)=o(n).
\]
Then
\[
HT(T_n)<HT(P_n)
\]
for all sufficiently large $n$.
\end{corollary}

\begin{proof}
By Proposition~\ref{prop:path-max-small-diameter},
\[
\mathcal{A}(T_n)<\mathcal{A}(P_n)
\]
for all sufficiently large $n$.

Put
\[
D_n=\operatorname{diam}(T_n).
\]
Since $T_n$ is a tree,
\[
Kf(T_n)=W(T_n).
\]
Moreover,
\[
\begin{aligned}
Kf(T_n)
=
W(T_n)
&=
\sum_{\{u,v\}\subseteq V(T_n)}
d_{T_n}(u,v)\\
&\leq
\binom{n}{2}D_n.
\end{aligned}
\]
Since $D_n=o(n)$,
\[
Kf(T_n)=o(n^3).
\]

On the other hand,
\[
Kf(P_n)
=
W(P_n)
=
\frac{n(n^2-1)}{6}
\sim
\frac{n^3}{6}.
\]
Thus,
\[
Kf(T_n)<Kf(P_n)
\]
for all sufficiently large $n$.

Using
\[
HT(T)
=
(n-1)Kf(T)+\mathcal{A}(T),
\]
we obtain
\[
\begin{aligned}
HT(T_n)
&=
(n-1)Kf(T_n)+\mathcal{A}(T_n)\\
&<
(n-1)Kf(P_n)+\mathcal{A}(P_n)\\
&=
HT(P_n)
\end{aligned}
\]
for all sufficiently large $n$.
\end{proof}

We next give a more explicit result for a particular class of starlike trees.
Such trees have bounded diameter when the lengths of their arms are bounded,
so the preceding proposition already gives an asymptotic result.
The following argument, however, provides the explicit threshold $n\geq13$.

A starlike tree is a tree having a vertex $c$ such that every component
of $T-c$ is a path 
and the unique vertex of that component adjacent
to $c$ is an endpoint of the path. A one-vertex path is allowed.
We call $c$ the center. Each arm consists of one such component,
the vertex $c$, and the edge joining $c$ to that component.
The length of an arm is its number of edges, including this joining edge.

\begin{theorem}
\label{thm:path-max-starlike}
Let $T$ be a starlike tree of order $n\geq13$ such that every arm
has length at most $3$.
Then
\[
\mathcal{A}(T)
<
\mathcal{A}(P_n).
\]
\end{theorem}

\begin{proof}
Let $c$ be the center of $T$, and consider an arm
\[
c=v_0,v_1,\ldots,v_\ell,
\qquad
\ell\in\{1,2,3\}.
\]
For $1\leq r\leq\ell$, deleting the edge $v_{r-1}v_r$ leaves
a component containing $v_r$ with
\[
\ell-r+1
\]
vertices.

Hence, when moving from $v_{r-1}$ to $v_r$, the distances to these
$\ell-r+1$ vertices decrease by $1$, while the distances to the remaining
$n-(\ell-r+1)$ vertices increase by $1$. Therefore,
\[
\operatorname{Tr}_T(v_r)
-
\operatorname{Tr}_T(v_{r-1})
=
n-2(\ell-r+1).
\]

Thus, relative to the transmission of the center $c$, the possible
increases along an arm are
\[
n-2
\]
for an arm of length $1$,
\[
n-4,\qquad 2n-6
\]
for an arm of length $2$, and
\[
n-6,\qquad 2n-10,\qquad 3n-12
\]
for an arm of length $3$.

Since $n\geq13$, all these quantities are positive.
Hence $c$ has minimum transmission, and
\[
t_n-t_1\leq3n-12.
\]
By Corollary~\ref{cor:A-transmission-range},
\[
\mathcal{A}(T)
\leq
\left\lfloor\frac{n^2}{4}\right\rfloor(3n-12).
\]

Suppose first that $n$ is even.
Then $n\geq14$, and Proposition~\ref{prop:path-A} gives
\[
\mathcal{A}(P_n)
=
\frac{n^2(n^2-4)}{24}.
\]
Therefore,
\[
\begin{aligned}
\mathcal{A}(P_n)-\mathcal{A}(T)
&\geq
\frac{n^2(n^2-4)}{24}
-
\frac{n^2}{4}(3n-12)\\
&=
\frac{n^2}{24}
(n^2-18n+68)\\
&=
\frac{n^2}{24}
\bigl((n-14)(n-4)+12\bigr)\\
&>
0.
\end{aligned}
\]

Now suppose that $n$ is odd.
Then
\[
\mathcal{A}(P_n)
=
\frac{(n^2-1)(n^2-3)}{24},
\]
and
\[
\mathcal{A}(T)
\leq
\frac{n^2-1}{4}(3n-12).
\]
Hence,
\[
\begin{aligned}
\mathcal{A}(P_n)-\mathcal{A}(T)
&\geq
\frac{(n^2-1)(n^2-3)}{24}
-
\frac{n^2-1}{4}(3n-12)\\
&=
\frac{n^2-1}{24}
(n^2-18n+69)\\
&=
\frac{n^2-1}{24}
\bigl((n-13)(n-5)+4\bigr)\\
&>
0.
\end{aligned}
\]
Thus,
\[
\mathcal{A}(T)<\mathcal{A}(P_n).
\]
\end{proof}

\begin{corollary}
\label{cor:HT-starlike}
Let $T$ be a starlike tree of order $n\geq13$ such that every arm
has length at most $3$.
Then
\[
HT(T)<HT(P_n).
\]
\end{corollary}

\begin{proof}
Since $Kf(T)=W(T)$ for every tree and the path $P_n$ uniquely
maximizes the Wiener index among trees of order $n$
\cite{EntringerJacksonSnyder1976},
\[
Kf(T)\leq Kf(P_n).
\]
By Theorem~\ref{thm:path-max-starlike},
\[
\mathcal{A}(T)<\mathcal{A}(P_n).
\]
Therefore,
\[
\begin{aligned}
HT(T)
&=
(n-1)Kf(T)+\mathcal{A}(T)\\
&<
(n-1)Kf(P_n)+\mathcal{A}(P_n)\\
&=
HT(P_n).
\end{aligned}
\]
\end{proof}

We next prove the first two partial-sum comparisons, including
an equality condition that will justify the uniqueness implication.

\begin{lemma}
\label{lem:partial-sum-rigidity}
Let $T$ be a tree of order $n\geq4$, and put
$R_n=\lfloor(n-1)^2/4\rfloor$. Then
\[
D_1(T)\leq D_1(P_n)=R_n
\]
and
\[
D_2(T)\leq D_2(P_n)=
\begin{cases}
2R_n, & n \text{ even},\\
2R_n-1, & n \text{ odd}.
\end{cases}
\]
Moreover, equality in the second inequality holds if and only if
$T\cong P_n$.
\end{lemma}

\begin{proof}
Let $c$ be a vertex of minimum transmission. For a vertex $v\ne c$,
write the $c$--$v$ path as $c=v_0,v_1,\ldots,v_L=v$, and let $s_i$
be the number of vertices in the component containing $v_i$ after
$v_{i-1}v_i$ is deleted. The edge transmission formula gives
\[
\operatorname{Tr}_T(v)-\operatorname{Tr}_T(c)
=\sum_{i=1}^L(n-2s_i)
\leq\sum_{i=1}^L\bigl(n-2(L-i+1)\bigr)
=L(n-L-1)
\leq R_n.
\]
Here $s_i\geq L-i+1$, and equality in the first inequality holds
if and only if the component of $T-c$ containing $v$ consists exactly
of $v_1,\ldots,v_L$, with the indicated path edges.
In particular, that component is a path attached to $c$ at an endpoint.
Thus $D_1(T)\leq R_n$.

Every component of $T-c$ has at most $n/2$ vertices: otherwise the
neighbor of $c$ in that component would have smaller transmission.
If all these component sizes are strictly less than $n/2$, transmission
strictly increases along every path starting at $c$, since the sizes
$s_i$ strictly decrease along such a path. In that case $c$ is the
unique vertex of minimum transmission. This applies in particular
when $n$ is odd.

Let $t_1\leq\cdots\leq t_n$ be the ordered transmissions. Then
\[
D_2(T)=2D_1(T)-(t_n-t_{n-1})-(t_2-t_1).
\]
For odd $n$, the minimum is unique and transmissions are integers,
so $t_2-t_1\geq1$. For even $n$, both subtracted terms are nonnegative.
The stated bounds for $D_2(T)$ follow. The corresponding values for
the path follow directly from
\[
\operatorname{Tr}_{P_n}(v_i)
=\binom{i}{2}+\binom{n-i+1}{2},\qquad 1\leq i\leq n,
\]
where $v_1,\ldots,v_n$ occur in their natural order along the path.

Suppose now that $D_2(T)=D_2(P_n)$. The preceding inequalities imply
$D_1(T)=R_n$ and $t_{n-1}=t_n$. Hence there are distinct vertices $v,w$
of maximum transmission. The equality conditions in the bound for
$D_1(T)$ show that the $c$--$v$ and $c$--$w$ paths lie in distinct
components of $T-c$ and that each of these components is precisely
the corresponding path with $c$ removed.
Indeed, along a path starting at a minimum-transmission vertex,
the first edge increment is nonnegative and all later increments
are positive. A path component can therefore contain only one
vertex of maximum transmission, since $R_n>0$.

If $n=2m+1$, equality in $L(n-L-1)\leq m^2$ forces both paths to
have length $m$. They therefore contain all $2m+1$ vertices of $T$,
so $T\cong P_n$.

If $n=2m$, each of these two paths has length $m-1$ or $m$.
Equality in the bound for $D_2(T)$ also gives $t_1=t_2$.
If one path has length $m$, the other must have length $m-1$,
and together they contain every vertex; again $T\cong P_n$.
The only remaining possibility is that both paths have length $m-1$.
There is then exactly one vertex outside their union, and it must be
adjacent to $c$. The components of $T-c$ have sizes $m-1,m-1,1$,
all strictly less than $m$ because $m\geq2$. Thus $c$ is the unique
vertex of minimum transmission, contradicting $t_1=t_2$.
The converse follows by taking $T=P_n$.
\end{proof}

For $n=2,3$, the path is the only tree up to isomorphism, so the
comparison for $D_1$ also holds in these remaining admissible orders.

Theorem~\ref{thm:A-Dk} and Lemma~\ref{lem:partial-sum-rigidity}
give a sufficient condition for the full assertion of
Conjecture~\ref{conj:path-max}.
Indeed, suppose that $D_k(T)\leq D_k(P_n)$ for every
$1\leq k\leq\lfloor n/2\rfloor$.
The positive coefficients in Theorem~\ref{thm:A-Dk} give
\[
\mathcal{A}(T)\leq\mathcal{A}(P_n).
\]
If equality holds, every partial-sum comparison must be an equality.
For $n\geq4$, equality for $k=2$ and
Lemma~\ref{lem:partial-sum-rigidity} imply $T\cong P_n$.
For $n=2,3$, the conclusion is automatic.
We therefore propose the following stronger conjecture, whose cases
$k=1,2$ have now been established in every admissible order.

\begin{conjecture}
\label{conj:Dk}
Let $T$ be a tree of order $n$.
Then, for every
\[
1\leq k\leq
\left\lfloor\frac{n}{2}\right\rfloor,
\]
we have
\[
D_k(T)
\leq
D_k(P_n).
\]
\end{conjecture}

We checked both conjectures exhaustively for $2\leq n\leq15$.
We used Python~3.13.5 and NetworkX~3.6.1, specifically
\texttt{networkx.nonisomorphic\_trees(n)}.
This function implements the Wright--Richmond--Odlyzko--McKay algorithm
\cite{WrightRichmondOdlyzkoMcKay1986}, which generates one representative
of every isomorphism class of trees of the specified order, without
repetition. The complete program \texttt{verify\_trees.py}, its pinned
dependency, and its output files are supplied as supplementary material.
For reproducibility, the computation is specified as follows.

\begin{enumerate}
\item For each generated tree $T$, perform a breadth-first search from
every vertex $v$ and compute
$\operatorname{Tr}_T(v)=\sum_{x\in V(T)}d_T(v,x)$.
Sort the resulting integers as $t_1\leq\cdots\leq t_n$, retaining
all repeated entries.
\item For every $1\leq k\leq\lfloor n/2\rfloor$, compute
$D_k(T)=\sum_{i=n-k+1}^{n}t_i-\sum_{i=1}^{k}t_i$ and compare it with
$D_k(P_n)$. The path transmissions are computed independently from
\[
\operatorname{Tr}_{P_n}(i)
=\frac{i(i-1)}2+\frac{(n-i)(n-i+1)}2,
\qquad 1\leq i\leq n.
\]
\item Compute
$\mathcal{A}(T)=\sum_{1\leq i<j\leq n}(t_j-t_i)$ directly.
Keep the largest value encountered and a count of its maximizers;
reset the count to $1$ when a larger value is found and increment it
when the same value is found.
Also count trees for which $D_k(T)=D_k(P_n)$ for every admissible $k$.
\item Use exact integer arithmetic for every sum, comparison and tie.
As consistency checks, verify the transmissions by the independent
rerooting identity
$\operatorname{Tr}_T(v)=\operatorname{Tr}_T(u)+n-2s$
for a parent--child edge $uv$, where the subtree rooted at $v$ has
$s$ vertices, and verify the representation of
$\mathcal{A}(T)$ in Theorem~\ref{thm:A-Dk}.
Check for repeated isomorphism classes by canonical tree codes.
\end{enumerate}

Table~\ref{tab:tree-enumeration} gives the results at each order.
Here $N_n$ is the number of trees enumerated, $M_n$ is the number
attaining the maximum of $\mathcal{A}$, and $Q_n$ is the number
satisfying $D_k(T)=D_k(P_n)$ simultaneously for all admissible $k$.
The total is $13187$ trees and $89460$ partial-sum comparisons.
No comparison violated $D_k(T)\leq D_k(P_n)$.
For every listed order, the unique maximizer of $\mathcal{A}$ was
identified as $P_n$; in particular, both conjectures hold in this
finite range. The supplementary output also records the number of
maximizers of each individual $D_k$, for which ties need not be unique.

\begin{table}[htbp]
\centering
\caption{Exact enumeration of trees of orders $2$ through $15$.}
\label{tab:tree-enumeration}
\begin{tabular}{r|r|r|r|r}
$n$ & $N_n$ & $\max_T\mathcal{A}(T)=\mathcal{A}(P_n)$ & $M_n$ & $Q_n$\\
\hline
2  & 1    & 0    & 1 & 1\\
3  & 1    & 2    & 1 & 1\\
4  & 2    & 8    & 1 & 1\\
5  & 3    & 22   & 1 & 1\\
6  & 6    & 48   & 1 & 1\\
7  & 11   & 92   & 1 & 1\\
8  & 23   & 160  & 1 & 1\\
9  & 47   & 260  & 1 & 1\\
10 & 106  & 400  & 1 & 1\\
11 & 235  & 590  & 1 & 1\\
12 & 551  & 840  & 1 & 1\\
13 & 1301 & 1162 & 1 & 1\\
14 & 3159 & 1568 & 1 & 1\\
15 & 7741 & 2072 & 1 & 1\\
\hline
\end{tabular}
\end{table}

\section{Conclusion}
\label{sec:conclusion}

We studied the hitting-time asymmetry index using its relation to
distance-based invariants of trees.
The classical tree hitting-time formula gives $\mathcal{A}(T)=TTI(T)$.
From this connection we obtained the comparison
$\mathcal{A}(T)\geq Mo(T)$, with equality precisely for stars,
and bounds involving the Wiener and hyper-Wiener indices.
The ordered-gap and range formulas were recalled as tree
specializations of our earlier results
\cite{TamuraPalaciosPetojevic2026}.

The path maximum conjecture, including uniqueness, was already posed
in the conclusion of \cite{TamuraPalaciosPetojevic2026}.
Here we developed the stronger partial-sum comparison
$D_k(T)\leq D_k(P_n)$ and its positive-coefficient connection with
$\mathcal{A}(T)$.
Lemma~\ref{lem:partial-sum-rigidity} proves the cases $k=1,2$ in
every admissible order and characterizes the path by equality for
$k=2$ when $n\geq4$.
Thus the full partial-sum conjecture implies the earlier path
conjecture, including its uniqueness assertion.

We also proved the strict path inequality for every family of trees
with $\operatorname{diam}(T_n)=o(n)$, for all sufficiently large $n$,
and for starlike trees with arms of length at most $3$ when $n\geq13$.
The corresponding strict inequalities for the hitting time index
follow as well.
Both conjectures were verified by exact enumeration for every
non-isomorphic tree of orders $2$ through $15$;
the code and order-by-order results make this finite verification
reproducible.

The remaining open problem in Conjecture~\ref{conj:Dk} is to prove
the comparisons for $3\leq k\leq\lfloor n/2\rfloor$ in arbitrary
order. By Theorem~\ref{thm:A-Dk} and
Lemma~\ref{lem:partial-sum-rigidity}, this would resolve
Conjecture~\ref{conj:path-max}, including uniqueness.
Proposition~\ref{prop:A-implies-HT} would then also imply that
the path uniquely maximizes the hitting time index among trees of
fixed order.

\section*{Acknowledgments}

The authors thank the anonymous referee for a careful reading of
the manuscript and for helpful comments that improved the exposition
and clarified the relationship with earlier work.
In particular, we are grateful to the referee for pointing out the
need to justify the uniqueness assertion in the implication from
the partial-sum conjecture to the path maximum conjecture.
This observation led us to prove the equality characterization
for $D_2$ in Lemma~\ref{lem:partial-sum-rigidity} and to complete
the proof of this implication, including uniqueness.



\begin{thebibliography}{99}

\bibitem{AlizadehXuKlavzar2021}
Y.~Alizadeh, K.~Xu and S.~Klav\v{z}ar,
On the Mostar index of trees and product graphs,
\textit{Filomat}
\textbf{35} (2021), 4637--4643.

\bibitem{Azari2025}
M.~Azari,
A new measure for transmission irregularity extent of graphs,
\textit{Commun. Comb. Optim.}
\textbf{10} (2025), 1017--1037.

\bibitem{ChandraEtAl1989}
A.~K.~Chandra, P.~Raghavan, W.~L.~Ruzzo,
R.~Smolensky and P.~Tiwari,
The electrical resistance of a graph captures its commute and cover times,
in: \textit{Proceedings of the Twenty-First Annual ACM Symposium on Theory of Computing},
574--586, 1989.

\bibitem{DoslicEtAl2018}
T.~Do\v{s}li\'c, I.~Martinjak, R.~\v{S}krekovski,
S.~Tipuri\'c Spu\v{z}evi\'c and I.~Zubac,
Mostar index,
\textit{J. Math. Chem.}
\textbf{56} (2018), no.~10, 2995--3013.

\bibitem{DoyleSnell1984}
P.~G.~Doyle and J.~L.~Snell,
\textit{Random Walks and Electrical Networks},
Carus Mathematical Monographs, Vol.~22,
Mathematical Association of America,
Washington, DC, 1984.

\bibitem{EntringerJacksonSnyder1976}
R.~C.~Entringer, D.~E.~Jackson and D.~A.~Snyder,
Distance in graphs,
\textit{Czechoslovak Math. J.}
\textbf{26} (1976), no.~2, 283--296.

\bibitem{GeorgakopoulosWagner2017}
A.~Georgakopoulos and S.~Wagner,
Hitting times, cover cost, and the Wiener index of a tree,
\textit{J. Graph Theory}
\textbf{84} (2017), 311--326.

\bibitem{GutmanMohar1996}
I.~Gutman and B.~Mohar,
The quasi-Wiener and the Kirchhoff indices coincide,
\textit{J. Chem. Inf. Comput. Sci.}
\textbf{36} (1996), 982--985.

\bibitem{HeEtAl2026}
M.~He, Y.~Mao, B.~Furtula and X.~Zhang,
Hitting time index of trees,
\textit{J. Math. Chem.}
\textbf{64} (2026), Article~7.

\bibitem{KleinEtAl1995}
D.~J.~Klein, I.~Lukovits and I.~Gutman,
On the definition of the hyper-Wiener index for cycle-containing structures,
\textit{J. Chem. Inf. Comput. Sci.}
\textbf{35} (1995), 50--52.

\bibitem{KleinRandic1993}
D.~J.~Klein and M.~Randi\'c,
Resistance distance,
\textit{J. Math. Chem.}
\textbf{12} (1993), 81--95.

\bibitem{LiangEtAl2026}
J.~Liang, M.~He, B.~Xing, Y.~Mao and B.~Furtula,
Hitting-time index of trees: bounds, relationships, and exact formulas,
\textit{Discrete Math. Lett.}
\textbf{18} (2026), 8--15.

\bibitem{OrlicEtAl2026}
S.~Orli\'c, J.~L.~Palacios and A.~Petojevi\'c,
Hitting time index for broom graphs,
\textit{AppliedMath}
\textbf{6} (2026), Article~93.

\bibitem{Palacios2025}
J.~L.~Palacios,
A new probabilistic molecular index,
\textit{MATCH Commun. Math. Comput. Chem.}
\textbf{93} (2025), 499--507.

\bibitem{PalaciosPetojevic2026}
J.~L.~Palacios and A.~Petojevi\'c,
An edge operation that increases the hitting time index of trees,
\textit{Mathematics}
\textbf{14} (2026), Article~2525.

\bibitem{PalaciosSantamaria2025}
J.~L.~Palacios and A.~Santamar\'ia,
Some new results for the hitting time index,
\textit{MATCH Commun. Math. Comput. Chem.}
\textbf{94} (2025), 427--445.

\bibitem{PalaciosTamuraWibergPetojevic2026}
J.~L.~Palacios, S.~Tamura, J.~Wiberg and A.~Petojevi\'c,
The hitting time index: bounds, a sharp threshold, the proof of a conjecture
and the disproof of another conjecture,
manuscript submitted for publication, 2026.

\bibitem{TamuraPalaciosPetojevic2026}
S.~Tamura, J.~L.~Palacios and A.~Petojevi\'c,
A decomposition of the hitting time index using the Kirchhoff index
and an asymmetry term,
arXiv:2610.05663 (2026).

\bibitem{Tetali1991}
P.~Tetali,
Random walks and the effective resistance of networks,
\textit{J. Theor. Probab.}
\textbf{4} (1991), 101--109.

\bibitem{WrightRichmondOdlyzkoMcKay1986}
R.~A.~Wright, B.~Richmond, A.~Odlyzko and B.~D.~McKay,
Constant time generation of free trees,
\textit{SIAM J. Comput.}
\textbf{15} (1986), no.~2, 540--548.

\bibitem{YangJiang2008}
Y.~Yang and X.~Jiang,
Unicyclic graphs with extremal Kirchhoff index,
\textit{MATCH Commun. Math. Comput. Chem.}
\textbf{60} (2008), 107--120.

\end{thebibliography}
\end{document}